\documentclass[11pt]{article}
\usepackage[T1]{fontenc}
\usepackage{lmodern}
\usepackage[margin=1in]{geometry}
\usepackage{amsmath,amssymb,amsthm,mathtools}
\usepackage{booktabs,array,enumitem,microtype}
\usepackage{tikz}
\usepackage[unicode,colorlinks=true,linkcolor=blue!45!black,citecolor=blue!45!black,urlcolor=blue!45!black]{hyperref}
\usepackage[nameinlink,noabbrev]{cleveref}
\numberwithin{equation}{section}
\newtheorem{theorem}{Theorem}[section]
\newtheorem{lemma}[theorem]{Lemma}
\newtheorem{proposition}[theorem]{Proposition}
\newtheorem{corollary}[theorem]{Corollary}
\newtheorem{question}[theorem]{Question}
\theoremstyle{definition}

\theoremstyle{remark}
\newtheorem{remark}[theorem]{Remark}
\newcommand{\R}{\mathbb R}
\newcommand{\Sg}{\mathcal S}

\newcommand{\mr}{\operatorname{mr}}
\newcommand{\nullity}{\operatorname{null}}

\newcommand{\rank}{\operatorname{rank}}
\newcommand{\ft}{\operatorname{ft}}

\newcommand{\one}{\mathbf1}

\newcommand{\Z}{Z}
\newcommand{\Zs}{Z^*}

\setlist[enumerate]{itemsep=2pt,topsep=4pt}
\hypersetup{pdftitle={On two open problems concerning fractional zero forcing},pdfauthor={Seyed Ahmad Mojallal},pdfsubject={Counterexamples for fractional zero forcing}}
\title{On two open problems concerning fractional zero forcing}
\author{Seyed Ahmad Mojallal\\[2pt]
\small Department of Mathematics, Simon Fraser University\\
\small Burnaby, British Columbia, Canada}
\date{}
\begin{document}
\maketitle

\begin{abstract}
We give negative answers to two questions concerning the fort number, fractional zero forcing number, zero forcing number, and maximum nullity of a graph. We construct a connected graph $D$ of order $17$ for which $\ft(D)=M(D)=3<Z^*(D)=10/3<Z(D)=4$. We also construct a family of connected graphs satisfying $\ft(G)=1<Z^*(G)=Z(G)=M(G)=2$. Counterexamples to both questions exist at every order at least $17$ and $11$, respectively. Furthermore, we show that the differences $Z^*(G)-M(G)$ and $Z(G)-\ft(G)$ can be arbitrarily large, the latter even when $Z^*(G)=Z(G)$.
\end{abstract}



\section{Introduction}\label{sec:intro}

Zero forcing was introduced in \cite{AIM2008} to obtain an upper bound for the maximum nullity of a graph. For a graph $G$ of order $n$, let $\Sg(G)$ denote the set of real symmetric $n\times n$ matrices $A=[a_{ij}]$ such that, for distinct $i,j$, $a_{ij}\ne0$ if and only if $ij\in E(G)$. The maximum nullity of $G$ is $M(G)=\max\{\nullity A:A\in\Sg(G)\}$.

In the zero forcing process, vertices are either filled or unfilled. Its rule is very simple: a filled vertex with exactly one unfilled neighbor can force that neighbor to become filled. A set of vertices is a zero forcing set if, starting with precisely those vertices filled, repeated application of this rule fills every vertex of $G$. The zero forcing number $Z(G)$ is the minimum cardinality of a zero forcing set. It was shown in \cite{AIM2008} that $M(G)\le Z(G)$.

A fort of $G$ is a nonempty set $F\subseteq V(G)$ such that $|N_G(v)\cap F|\ne1$ for every $v\notin F$. A set is a zero forcing set if and only if it intersects every fort. Cameron, Hogben, Kenter, Mojallal, and Schuerger \cite{CameronEtAl2026} introduced the fort number $\ft(G)$, the maximum cardinality of a collection of pairwise disjoint forts, and the fractional zero forcing number $Z^*(G)$, the fractional transversal number of the hypergraph of minimal forts. For every graph $G$,
\begin{equation}\label{eq:hierarchy}
\ft(G)\le Z^*(G)\le Z(G)\quad\text{and}\quad M(G)\le Z(G).
\end{equation}

In \cite[Question~6.1]{CameronEtAl2026}, it was asked whether $Z^*(G)$ is a lower bound for $M(G)$. This inequality was also investigated computationally in \cite{CameronPulaj2025}. In this work we give a negative answer by establishing the following result.

\begin{theorem}\label{thm:main}
There is a connected graph $D$ of order seventeen and size twenty-two such that
\[
\ft(D)=M(D)=3<Z^*(D)=\frac{10}{3}<Z(D)=4.
\]
For every integer $n\ge 17$, there is a connected graph of order $n$ with the same four parameter values.
\end{theorem}

It follows from \eqref{eq:hierarchy} that $\ft(G)=Z(G)$ implies $Z^*(G)=Z(G)$. The converse was established for trees in \cite{CameronEtAl2026}, and the question of whether it holds for all graphs was posed in \cite[Question~4.24]{CameronEtAl2026}. Our second result gives a negative answer to this question.

\begin{theorem}\label{E:thm:intro-main}
For every pair of integers $r,s\ge2$, there is a connected graph $G_{r,s}$ of order $2r+2s+3$ satisfying
\[
\ft(G_{r,s})=1<2=Z^*(G_{r,s})=Z(G_{r,s})=M(G_{r,s}).
\]
Such examples exist at every order at least eleven. A more general family on two parallel paths contains exponentially many labeled examples.
\end{theorem}

The paper is organized as follows. In Section~\ref{sec:prelim}, we recall some preliminary results and establish an invariance property under subdivision of a pendant edge. In Section~\ref{sec:counter17}, we prove Theorem~\ref{thm:main}. Section~\ref{sec:equality} is devoted to the proof of Theorem~\ref{E:thm:intro-main} and a more general family of counterexamples. In Section~\ref{sec:separations}, we establish simultaneous strict inequalities and unbounded differences between the parameters. We conclude with related questions.

\section{Preliminaries and elementary reductions}\label{sec:prelim}

All graphs are finite, simple, and undirected. The minimum rank of $G$ is $\mr(G)=\min\{\rank A:A\in\Sg(G)\}=|V(G)|-M(G)$.
We take all four parameters to be zero on the empty graph. The vector $e_v$ denotes a standard basis vector.

A set is zero forcing if and only if it meets every fort: a fort disjoint from the initial filled set cannot be entered by a first force, whereas the nonempty set of unfilled vertices at a stalled process is a fort.

By linear programming duality, the fractional transversal and fractional matching numbers of the fort hypergraph coincide (see \cite{CameronEtAl2026}). The corresponding formulations, using all forts rather than only minimal forts, are
\begin{equation}\label{eq:primal}
Z^*(G)=\min\left\{\sum_{v\in V(G)}w_v:w_v\ge0,\quad\sum_{v\in F}w_v\ge1\text{ for every fort }F\right\}
\end{equation}
 and
\begin{equation}\label{eq:dual}
Z^*(G)=\max\left\{\sum_F y_F:y_F\ge0,\quad\sum_{F\ni v}y_F\le1\text{ for every }v\right\}.
\end{equation}
They give $\ft\le Z^*\le Z$. The inequality $M\le Z$ follows by propagating zeros in a null vector along a zero forcing sequence \cite{AIM2008}.

\begin{proposition}\label{prop:complete-parameters}
For $n\ge2$,
\[
\ft(K_n)=\left\lfloor\frac n2\right\rfloor,\qquad
Z^*(K_n)=\frac n2,\qquad M(K_n)=Z(K_n)=n-1.
\]
\end{proposition}
\begin{proof}
The forts are exactly the sets of size at least two. Disjoint pairs give the fort number. Assigning weight $1/2$ to each vertex is a fractional cover, and assigning weight $1/(n-1)$ to every two-vertex fort is a fractional packing of the same total weight $n/2$. The all-ones matrix has rank one, and $n-1$ initially filled vertices are necessary and sufficient for zero forcing.
\end{proof}

Thus $M(K_n)>Z^*(K_n)$ for $n\ge3$. In conjunction with Theorem~\ref{thm:main}, this shows that $M$ and $Z^*$ are incomparable.

\begin{lemma}\label{lem:additivity}
Each of $M,\ft,Z^*,Z$ is additive on disjoint unions.
\end{lemma}
\begin{proof}
The matrix and zero forcing assertions follow componentwise. A minimal fort of a disconnected graph lies in a single component: any nonempty component trace is already a fort. Thus the minimal-fort hypergraph is the disjoint union of those of the components. Its matching number and fractional transversal number are additive.
\end{proof}

For graphs meeting exactly at $v$ and with no other edges between their vertex sets, write $J\oplus_vB$ for their vertex sum.

\begin{lemma}[Cut-vertex formula \cite{BarioliFallatHogben2004}]\label{lem:cut-formula}
For a vertex sum $G=J\oplus_vB$,
\[
M(G)=\max\{M(J)+M(B),\ M(J-v)+M(B-v)\}-1.
\]
Equivalently,
\[
\mr(G)=\min\{\mr(J)+\mr(B),\ \mr(J-v)+\mr(B-v)+2\}.
\]
\end{lemma}

\begin{corollary}\label{lem:leaf}
If $G$ is obtained from $J$ by adjoining a leaf at $v$, then $M(G)=\max\{M(J),M(J-v)\}$.
\end{corollary}
\begin{proof}
Apply the cut-vertex formula with $B=K_2$.
\end{proof}

\subsection{Pendant subdivision invariance}\label{E:sec:pendant}

We record a common extension operation for the two counterexample families.

\begin{theorem}\label{E:thm:pendant-new}
Let $u$ be a leaf of $G$ with neighbor $v$, and let $G'$ be obtained by
subdividing the edge $uv$ once, introducing a new vertex $w$.  Then
\[
   \ft(G')=\ft(G),
   \qquad
   \Zs(G')=\Zs(G),
   \qquad
   \Z(G')=\Z(G).
\]
\end{theorem}

\begin{proof}
For a fort $F$ of $G$, define
\begin{equation}\label{E:eq:lift-fort}
L(F)=
\begin{cases}
F\cup\{w\},&u\in F,\\
F,&u\notin F.
\end{cases}
\end{equation}
The set $L(F)$ is a fort of $G'$.  Indeed, if $u\notin F$, then the fort
condition at the leaf $u$ in $G$ implies $v\notin F$, so neither $u$ nor
$w$ has exactly one neighbor in $L(F)$.  If $u\in F$, the only changed
neighbor count outside the fort occurs at $v$ when $v\notin F$: the neighbor
$u$ in $G$ is replaced by the neighbor $w$ in $G'$, so the count is
unchanged.

Conversely, let $F'$ be a fort of $G'$ and put
\[
   P(F')=F'\setminus\{w\}.
\]
This set is nonempty and is a fort of $G$.  To see this, first note that if
$u\notin F'$, then $w\notin F'$ because $u$ is a leaf of $G'$.  Since $w$
is then outside the fort, the fort condition at $w$ gives $v\notin F'$ as
well.  If $v\notin F'$ and $u\in F'$, then either $w\in F'$ or the outside
vertex $w$ would have exactly one fort neighbor.  Thus whenever $v$ is
outside the projected set, replacing the possible neighbor $w$ of $v$ in
$G'$ by the neighbor $u$ in $G$ preserves the relevant fort-neighbor count.
All other neighbor counts are unchanged.  Hence $P(F')$ is a fort of $G$.

A disjoint family of forts of $G$ lifts to a disjoint family in $G'$, so
$\ft(G')\ge\ft(G)$.  Projecting a disjoint family of forts of $G'$ yields a
disjoint family of nonempty forts of $G$, so the reverse inequality holds.

For the fractional parameter, let $x$ be feasible for \eqref{eq:primal} on $G$.
Set $x'_w=0$ and $x'_z=x_z$ for $z\in V(G)$.  Every fort $F'$ of $G'$
projects to a fort $P(F')$ of $G$, and
\[
   x'(F')=x(P(F'))\ge1.
\]
Thus $\Zs(G')\le\Zs(G)$.  Conversely, if $x'$ is feasible on $G'$, define a
weighting on $G$ by
\[
   x_u=x'_u+x'_w,
   \qquad
   x_z=x'_z\quad(z\ne u).
\]
For every fort $F$ of $G$, its lift $L(F)$ is a fort of $G'$ and
\[
   x(F)=x'(L(F))\ge1.
\]
The total weight is unchanged, proving $\Zs(G)\le\Zs(G')$.

Finally, let $S$ be a transversal of all forts of $G$.  Since every fort of
$G'$ projects to a fort of $G$, the same set $S\subseteq V(G')$ intersects
every fort of $G'$, and hence $\Z(G')\le\Z(G)$.  Conversely, if $S'$ is a
transversal of the forts of $G'$, replace $w$ by $u$ whenever $w\in S'$:
\[
   S=(S'\setminus\{w\})\cup
   \begin{cases}
      \{u\},&w\in S',\\
      \varnothing,&w\notin S'.
   \end{cases}
\]
Then $|S|\le|S'|$.  For every fort $F$ of $G$, the lifted fort $L(F)$ meets
$S'$; an intersection at $w$ is converted to an intersection at $u\in F$,
and every other intersection is unchanged.  Hence $S$ is a transversal of
the forts of $G$.  Therefore $\Z(G)\le\Z(G')$.
\end{proof}

\section{Counterexamples to \texorpdfstring{$Z^*(G)\le M(G)$}{Z*(G) <= M(G)}}\label{sec:counter17}

In this section the graph denoted by $G$ is the graph $D$ of Theorem~\ref{thm:main}.

\subsection{The construction}\label{sec:construction}

Let
$V(H)=\{v\}\cup\{a_\epsilon,p_\epsilon,b_\epsilon,c_\epsilon:\epsilon\in\{0,1\}\}.
$
Write $\bar\epsilon=1-\epsilon$.  The edge set of $H$ consists of the edge $a_0a_1$ and, for each $\epsilon\in\{0,1\}$, the five edges
\begin{equation}\label{eq:Hedges}
a_\epsilon p_\epsilon,
\quad
a_\epsilon b_\epsilon,
\quad
b_\epsilon c_\epsilon,
\quad
va_\epsilon,
\quad
vc_\epsilon.
\end{equation}
Thus $H$ has $9$ vertices and $11$ edges.  Let
\[
K=H-v.
\]
Finally, take two copies $H_1,H_2$ of $H$ and identify their roots $v$.  The resulting one-vertex sum is denoted by
\[
G=H_1\oplus_v H_2.
\]
For $i\in\{1,2\}$, the vertices in the $i$th copy are denoted by
$a_{i,\epsilon},p_{i,\epsilon},b_{i,\epsilon},c_{i,\epsilon}.
$
The graph $G$ has $17$ vertices and $22$ edges.

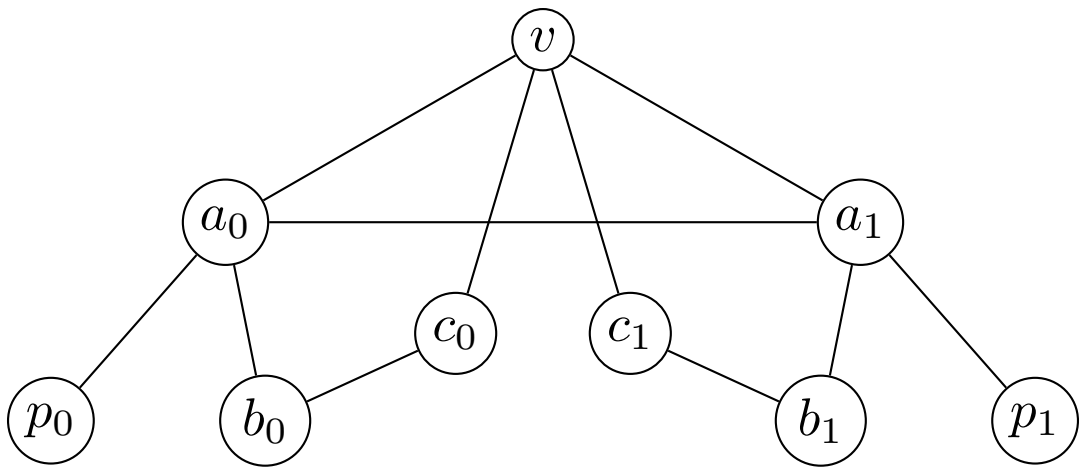
\begin{figure}[ht]
\centering
\begin{tikzpicture}[scale=1.05,
 every node/.style={circle,draw,inner sep=1.7pt,font=\small}]
\node (v)  at (0,2.4) {$v$};
\node (a0) at (-2.0,1.25) {$a_0$};
\node (a1) at ( 2.0,1.25) {$a_1$};
\node (p0) at (-3.1,0) {$p_0$};
\node (b0) at (-1.75,0) {$b_0$};
\node (c0) at (-0.55,0.55) {$c_0$};
\node (p1) at ( 3.1,0) {$p_1$};
\node (b1) at ( 1.75,0) {$b_1$};
\node (c1) at ( 0.55,0.55) {$c_1$};
\draw (a0)--(a1);
\draw (a0)--(p0) (a0)--(b0) (b0)--(c0) (v)--(a0) (v)--(c0);
\draw (a1)--(p1) (a1)--(b1) (b1)--(c1) (v)--(a1) (v)--(c1);
\end{tikzpicture}
\caption{The rooted graph $H$.  The counterexample $G$ is obtained from two copies of $H$ by identifying their vertices labeled $v$.}
\label{fig:H}
\end{figure}

\subsection{Maximum nullity}\label{sec:nullity}

We first determine the relevant parameters of $K$ and $H$.

\begin{lemma}\label{lem:K}
The graph $K$ satisfies
\[
M(K)=Z(K)=2
\qquad\text{and}\qquad
\mr(K)=6.
\]
\end{lemma}

\begin{proof}
The set $\{p_0,p_1\}$ is zero forcing in $K$.  A sequence of forces is
\[
p_0\to a_0,
\quad
p_1\to a_1,
\quad
a_0\to b_0,
\quad
a_1\to b_1,
\quad
b_0\to c_0,
\quad
b_1\to c_1.
\]
Since $K$ is connected and is not a path, $Z(K)\ne1$; hence $Z(K)=2$.

Let $A(K)$ be the adjacency matrix of $K$ and define
\[
B_K=A(K)+\sum_{\epsilon=0}^1
\left(e_{b_\epsilon}e_{b_\epsilon}^{\mathsf T}
     +e_{c_\epsilon}e_{c_\epsilon}^{\mathsf T}\right).
\]
Then $B_K\in\Sg(K)$.  For $\epsilon\in\{0,1\}$, put
$u_\epsilon=e_{p_\epsilon}-e_{b_\epsilon}+e_{c_\epsilon}$.
It is readily verified that $B_Ku_\epsilon=0$.  The two vectors $u_0,u_1$ have disjoint supports and are linearly independent, so $M(K)\ge2$.  Since $M(K)\le Z(K)=2$, equality holds.  As $|V(K)|=8$, we obtain $\mr(K)=6$.
\end{proof}

\begin{lemma}\label{lem:H}
The rooted graph $H$ satisfies
\[
M(H)=Z(H)=2
\qquad\text{and}\qquad
\mr(H)=7.
\]
In particular, the rank spread of $v$ is
\[
r_v(H):=\mr(H)-\mr(H-v)=1.
\]
\end{lemma}

\begin{proof}
The set $\{p_0,b_0\}$ is zero forcing in $H$.  A forcing sequence is
\[
p_0\to a_0,
\quad
b_0\to c_0,
\quad
c_0\to v,
\quad
a_0\to a_1,
\quad
v\to c_1,
\quad
c_1\to b_1,
\quad
a_1\to p_1.
\]
Again $H$ is connected and not a path, so $Z(H)=2$.

Define
\[
B_H=A(H)-e_{a_0}e_{a_0}^{\mathsf T}-e_{p_0}e_{p_0}^{\mathsf T}.
\]
The vectors
\[
x=e_{a_0}+e_{p_0}-e_{p_1}-e_{c_0}
\qquad\text{and}\qquad
y=e_v-e_{b_0}-e_{b_1}
\]
satisfy $B_Hx=B_Hy=0$.  They are linearly independent, whence $M(H)\ge2$.  The inequality $M(H)\le Z(H)=2$ gives $M(H)=2$, and therefore $\mr(H)=9-2=7$.  Lemma~\ref{lem:K} now gives $r_v(H)=7-6=1$.
\end{proof}

\begin{proposition}\label{thm:MG}
For the graph $G$ constructed above, $\mr(G)=14$ and $M(G)=3$.
\end{proposition}
\begin{proof}
By Lemmas~\ref{lem:K} and \ref{lem:H} and the cut-vertex formula,
\[
M(G)=\max\{2+2,2+2\}-1=3.
\]
Since $G$ has order $17$, $\mr(G)=14$.
\end{proof}

\subsection{The relevant forts}\label{sec:forts}

The fractional cover will be verified by a complete local classification.  For $X\subseteq V(K)$, let
\[
A_\epsilon=\one_{a_\epsilon\in X},\quad
P_\epsilon=\one_{p_\epsilon\in X},\quad
B_\epsilon=\one_{b_\epsilon\in X},\quad
C_\epsilon=\one_{c_\epsilon\in X}.
\]
Examining the four possible outside vertices in the $\epsilon$th arm shows that a nonempty set $X$ is a fort of $K$ exactly when, for each $\epsilon\in\{0,1\}$,
\begin{align}
A_\epsilon&\le P_\epsilon, \label{eq:fortlogic1}\\
B_\epsilon&\le C_\epsilon, \label{eq:fortlogic2}\\
B_\epsilon=0&\Longrightarrow A_\epsilon=C_\epsilon, \label{eq:fortlogic3}\\
A_\epsilon=0&\Longrightarrow P_\epsilon+B_\epsilon+A_{\bar\epsilon}\ne1. \label{eq:fortlogic4}
\end{align}
Indeed, these are precisely the conditions at the outside vertices $p_\epsilon,c_\epsilon,b_\epsilon,a_\epsilon$, respectively.

Let
$\rho(X)=|X\cap N_H(v)|
=|X\cap\{a_0,c_0,a_1,c_1\}|.
$
We use the following sets:
\begin{align*}
S_\epsilon&=\{p_\epsilon,b_\epsilon,c_\epsilon\},\\
U_\epsilon&=\{a_\epsilon,c_\epsilon,p_\epsilon,p_{\bar\epsilon}\},\\
V_\epsilon&=\{a_{\bar\epsilon},c_{\bar\epsilon},p_{\bar\epsilon},b_\epsilon,c_\epsilon\},\\
W&=S_0\cup S_1.
\end{align*}

\begin{lemma}\label{lem:branch-forts}
The following statements hold.
\begin{enumerate}[label=\textup{(\roman*)}]
\item There is no nonempty fort $X$ of $K$ with $\rho(X)=0$.
\item The forts of $K$ with $\rho(X)=1$ are exactly $S_0$ and $S_1$.
\item Every fort $X$ of $K$ with $\rho(X)\ge2$ contains at least one member of
\[
\{U_0,U_1,V_0,V_1,W\}.
\]
Each of these five sets is itself a fort of $K$ with at least two neighbors of $v$.
\end{enumerate}
\end{lemma}

\begin{proof}
If $\rho(X)=0$, then $A_\epsilon=C_\epsilon=0$ for both arms.  Equations \eqref{eq:fortlogic2} and \eqref{eq:fortlogic4} force $B_\epsilon=P_\epsilon=0$, so $X$ is empty.  This proves (i).

Suppose $\rho(X)=1$.  First observe from \eqref{eq:fortlogic2}--\eqref{eq:fortlogic3} that
\begin{equation}\label{eq:root-implication}
A_\epsilon=1\Longrightarrow C_\epsilon=1.
\end{equation}
Thus the unique selected neighbor of $v$ must be some $c_\epsilon$.  Since $A_\epsilon=0$ and $C_\epsilon=1$, equation \eqref{eq:fortlogic3} forces $B_\epsilon=1$.  Then \eqref{eq:fortlogic4} forces $P_\epsilon=1$.  In the other arm all four variables are zero.  Hence $X=S_\epsilon$.  Conversely, direct substitution in \eqref{eq:fortlogic1}--\eqref{eq:fortlogic4} shows that each $S_\epsilon$ is a fort.  This proves (ii).

Now suppose $\rho(X)\ge2$.  If $A_\epsilon=1$ for some $\epsilon$, then by \eqref{eq:root-implication}, $C_\epsilon=1$, and \eqref{eq:fortlogic1} gives $P_\epsilon=1$.  If $P_{\bar\epsilon}=1$, then $U_\epsilon\subseteq X$.  If $P_{\bar\epsilon}=0$, then $A_{\bar\epsilon}=0$ by \eqref{eq:fortlogic1}.  Applying \eqref{eq:fortlogic4} in the other arm, with $A_\epsilon=1$, forces $B_{\bar\epsilon}=1$; equation \eqref{eq:fortlogic2} then forces $C_{\bar\epsilon}=1$.  Hence $V_{\bar\epsilon}\subseteq X$.

It remains to consider the case $A_0=A_1=0$.  Since $\rho(X)\ge2$, we have $C_0=C_1=1$.  Equation \eqref{eq:fortlogic3} forces $B_0=B_1=1$, and then \eqref{eq:fortlogic4} forces $P_0=P_1=1$.  Thus $W\subseteq X$.  Finally, each displayed set satisfies the conditions \eqref{eq:fortlogic1}--\eqref{eq:fortlogic4} and has at least two neighbors of $v$.
\end{proof}

We also need the traces of forts of $H$ that contain the root.  Define
\begin{align*}
T&=\{b_0,b_1\},\\
T_\epsilon&=\{a_{\bar\epsilon},c_{\bar\epsilon},p_{\bar\epsilon},b_\epsilon\},\\
T_*&=\{a_0,a_1,c_0,c_1,p_0,p_1\}.
\end{align*}

\begin{lemma}\label{lem:rooted-traces}
If $R$ is a fort of $H$ containing $v$ and $Q=R\setminus\{v\}$, then $Q$ contains one of
$T,\, T_0,\, T_1,\, T_*.
$
Conversely, adjoining $v$ to any one of these four sets produces a fort of $H$.
\end{lemma}

\begin{proof}
For $Q\subseteq V(K)$, the condition that $\{v\}\cup Q$ is a fort of $H$ is equivalent, for each $\epsilon$, to
\begin{align}
P_\epsilon=0&\Longrightarrow A_\epsilon=0, \label{eq:rootlogic1}\\
B_\epsilon=0&\Longrightarrow A_\epsilon=C_\epsilon, \label{eq:rootlogic2}\\
A_\epsilon=0&\Longrightarrow P_\epsilon+B_\epsilon+A_{\bar\epsilon}\ge1, \label{eq:rootlogic3}\\
C_\epsilon=0&\Longrightarrow B_\epsilon=1. \label{eq:rootlogic4}
\end{align}
The only change from the fort conditions in $K$ is that the root $v$ is already a neighbor of $a_\epsilon$ and $c_\epsilon$.

If $C_0=C_1=0$, then \eqref{eq:rootlogic4} gives $B_0=B_1=1$, so $T\subseteq Q$.

Suppose exactly one of $C_0,C_1$ is zero; say $C_\epsilon=0$ and $C_{\bar\epsilon}=1$.  Then $B_\epsilon=1$.  If also $B_{\bar\epsilon}=1$, then $T\subseteq Q$.  Otherwise $B_{\bar\epsilon}=0$, so \eqref{eq:rootlogic2} yields $A_{\bar\epsilon}=C_{\bar\epsilon}=1$, and \eqref{eq:rootlogic1} yields $P_{\bar\epsilon}=1$.  Hence $T_\epsilon\subseteq Q$.

Finally suppose $C_0=C_1=1$.  If both $B_0,B_1$ are one, then $T\subseteq Q$.  If exactly one, say $B_\epsilon=1$ and $B_{\bar\epsilon}=0$, then \eqref{eq:rootlogic2} and \eqref{eq:rootlogic1} give $A_{\bar\epsilon}=P_{\bar\epsilon}=1$, so $T_\epsilon\subseteq Q$.  If $B_0=B_1=0$, then \eqref{eq:rootlogic2} gives $A_0=A_1=1$, and \eqref{eq:rootlogic1} gives $P_0=P_1=1$; hence $T_*\subseteq Q$.  The converse assertions follow by direct substitution in \eqref{eq:rootlogic1}--\eqref{eq:rootlogic4}.
\end{proof}

\subsection{The fractional zero forcing number}\label{sec:fractional}

Define a weight function $w:V(G)\to\R_{\ge0}$ by
\begin{equation}\label{eq:coverweights}
w(v)=0,
\qquad
w(a_{i,\epsilon})=0,
\qquad
w(c_{i,\epsilon})=\frac16,
\qquad
w(b_{i,\epsilon})=\frac14,
\qquad
w(p_{i,\epsilon})=\frac5{12}.
\end{equation}
Its total weight is
\[
w(V(G))
=4\left(\frac16+\frac14+\frac5{12}\right)
=\frac{10}{3}.
\]

The weights of the branch certificates from Lemmas~\ref{lem:branch-forts} and \ref{lem:rooted-traces} are
\begin{center}
\begin{tabular}{c@{\qquad}c}
\toprule
set & weight under $w$ in one branch\\
\midrule
$S_\epsilon$ & $5/6$\\
$U_\epsilon$ & $1$\\
$V_\epsilon$ & $1$\\
$W$ & $5/3$\\
$T$ & $1/2$\\
$T_\epsilon$ & $5/6$\\
$T_*$ & $7/6$\\
\bottomrule
\end{tabular}
\end{center}

\begin{proposition}\label{prop:cover}
The weight function \eqref{eq:coverweights} is a fractional fort cover of $G$.  Consequently,
\[
Z^*(G)\le\frac{10}{3}.
\]
\end{proposition}

\begin{proof}
Let $F$ be a fort of $G$.
First suppose $v\notin F$, and write
\[
F_i=F\cap V(K_i),
\qquad i=1,2.
\]
Every nonempty $F_i$ is a fort of $K_i$: all fort conditions away from $v$ are internal to the corresponding branch.  The additional condition at the outside vertex $v$ is
\[
|N_G(v)\cap F|\ne1.
\]
If some nonempty $F_i$ has at least two neighbors of $v$, then Lemma~\ref{lem:branch-forts}(iii) and the table above give $w(F_i)\ge1$, hence $w(F)\ge1$.  Otherwise every nonempty trace has exactly one neighbor of $v$.  Lemma~\ref{lem:branch-forts}(ii) says that such a trace is $S_0$ or $S_1$.  There cannot be exactly one nonempty trace, because then $v$ would have exactly one neighbor in $F$.  Hence both branches contain a type-one trace, and
\[
w(F)\ge\frac56+\frac56>1.
\]

Now suppose $v\in F$.  For each $i$, the set
\[
R_i=\{v\}\cup(F\cap V(K_i))
\]
is a fort of $H_i$: the fort conditions for vertices in the $i$th branch are exactly those inherited from $F$.  By Lemma~\ref{lem:rooted-traces}, each branch trace contains one of $T,T_0,T_1,T_*$ and therefore has weight at least $1/2$.  Since $w(v)=0$,
\[
w(F)\ge\frac12+\frac12=1.
\]
Thus every fort receives weight at least one.
\end{proof}

We next give a matching fractional packing.  For $i\in\{1,2\}$ and $\epsilon\in\{0,1\}$ define
\begin{align*}
U_{i,\epsilon}
&=\{a_{i,\epsilon},c_{i,\epsilon},p_{i,\epsilon},p_{i,\bar\epsilon}\},\\
V_{i,\epsilon}
&=\{a_{i,\bar\epsilon},c_{i,\bar\epsilon},p_{i,\bar\epsilon},
       b_{i,\epsilon},c_{i,\epsilon}\},
\end{align*}
and define
$R=\{v\}\cup\{b_{i,\epsilon}:i\in\{1,2\},\ \epsilon\in\{0,1\}\}.
$
Each $U_{i,\epsilon}$ and $V_{i,\epsilon}$ is a fort of $G$: it is a fort inside its branch by Lemma~\ref{lem:branch-forts}, and it contains at least two neighbors of the outside root $v$.  The set $R$ is also a fort.  Indeed, every outside $a_{i,\epsilon}$ and $c_{i,\epsilon}$ has exactly the two neighbors $v,b_{i,\epsilon}$ in $R$, while every outside $p_{i,\epsilon}$ has zero neighbors in $R$.

\begin{proposition}\label{prop:packing}
Assign weight $1/3$ to each of the eight forts $U_{i,\epsilon},V_{i,\epsilon}$ and assign weight $2/3$ to $R$.  This is a feasible fractional packing of forts of total weight $10/3$.  Consequently,
\[
Z^*(G)\ge\frac{10}{3}.
\]
\end{proposition}

\begin{proof}
The total load at each vertex type is as follows:
\[
\begin{array}{c|ccccc}
\text{vertex type}&a_{i,\epsilon}&p_{i,\epsilon}&c_{i,\epsilon}&b_{i,\epsilon}&v\\
\hline
\text{load}&2/3&1&1&1&2/3.
\end{array}
\]
For example, $a_{i,\epsilon}$ lies in $U_{i,\epsilon}$ and $V_{i,\bar\epsilon}$; $p_{i,\epsilon}$ lies in both $U$-forts in its branch and in $V_{i,\bar\epsilon}$; $c_{i,\epsilon}$ lies in $U_{i,\epsilon}$ and both $V$-forts in its branch; and $b_{i,\epsilon}$ lies in $V_{i,\epsilon}$ and $R$.  Thus every vertex load is at most one.  The total packing weight is
\[
8\cdot\frac13+\frac23=\frac{10}{3}.
\]
The dual formulation \eqref{eq:dual} gives the result.
\end{proof}

\begin{corollary}\label{cor:Zstar}
For the graph $G$,
$Z^*(G)=\frac{10}{3}.$
\end{corollary}

\begin{proof}
Combine Propositions~\ref{prop:cover} and \ref{prop:packing}.
\end{proof}

\subsection{The fort number and zero forcing number}\label{sec:remaining}

\begin{proposition}\label{prop:ftZ}
The graph $G$ satisfies
$\ft(G)=3
~\text{and}~
Z(G)=4.$
\end{proposition}

\begin{proof}
The three forts
$
U_{1,0},
\,
U_{2,0},
\,
R
$
are pairwise disjoint.  Therefore $\ft(G)\ge3$.  Since $\ft(G)\le Z^*(G)=10/3$ and $\ft(G)$ is an integer, $\ft(G)\le3$.  Hence $\ft(G)=3$.

The inequality $Z^*(G)\le Z(G)$ gives
\[
Z(G)\ge\left\lceil\frac{10}{3}\right\rceil=4.
\]
Conversely, the set
$\mathcal B=\{p_{1,0},b_{1,0},p_{2,0},p_{2,1}\}
$
is zero forcing.  A chronological list is
\begin{align*}
p_{1,0}&\to a_{1,0},&
 b_{1,0}&\to c_{1,0},&
 c_{1,0}&\to v,&
 a_{1,0}&\to a_{1,1},\\
p_{2,0}&\to a_{2,0},&
 p_{2,1}&\to a_{2,1},&
 a_{2,0}&\to b_{2,0},&
 b_{2,0}&\to c_{2,0},\\
a_{2,1}&\to b_{2,1},&
 b_{2,1}&\to c_{2,1},&
 v&\to c_{1,1},&
 c_{1,1}&\to b_{1,1},\\
a_{1,1}&\to p_{1,1}.&&&&
\end{align*}
Thus $Z(G)\le4$, proving equality.
\end{proof}

\begin{proof}[Proof of the finite assertion in Theorem~\ref{thm:main}]
Theorem~\ref{thm:MG}, Corollary~\ref{cor:Zstar}, and Proposition~\ref{prop:ftZ} give
\[
\ft(G)=M(G)=3
<Z^*(G)=\frac{10}{3}
<Z(G)=4.
\]
\end{proof}

\subsection{An infinite family of connected counterexamples}

Let $p=p_{1,0}$ be the indicated leaf in the first copy of $H$ inside $G$.

\begin{lemma}\label{lem:Gminus-p}
For the graph $G$ constructed in this section,
\[
M(G-p)=3.
\]
\end{lemma}

\begin{proof}
Let $H^-=H-p_0$ and $K^-=K-p_0$.  The set $\{a_0,p_1\}$ is zero forcing in $K^-$, with forces
\[
p_1\to a_1,\quad a_0\to b_0,\quad b_0\to c_0,\quad
 a_1\to b_1,\quad b_1\to c_1.
\]
A direct matrix certificate gives $M(K^-)=2$ and hence $\mr(K^-)=5$: take edge weights, in the order
\[
a_0b_0,\ b_0c_0,\ a_0a_1,\ a_1p_1,\ a_1b_1,\ b_1c_1,
\]
equal to $1,-1,1,-1,1,1$, and diagonal entries $-1$ at $b_1,c_1$.  The kernel contains
\[
e_{a_0}+e_{c_0}+e_{p_1},
\qquad
e_{p_1}+e_{b_1}+e_{c_1}.
\]

Similarly, $\{v,c_0\}$ is zero forcing in $H^-$.  A zero-diagonal matrix in $\Sg(H^-)$ is obtained by assigning edge weights
\[
\begin{array}{c|rrrrrrrrrr}
\text{edge}
&va_0&vc_0&va_1&vc_1&a_0b_0&b_0c_0&a_0a_1&a_1p_1&a_1b_1&b_1c_1\\
\hline
\text{weight}
&1&-1&1&1&-1&1&1&-1&-1&-1.
\end{array}
\]
Its kernel contains
\[
e_v+e_{b_0}+e_{b_1},
\qquad
e_{a_0}+e_{c_0}+e_{p_1}.
\]
Hence $M(H^-)=2$ and $\mr(H^-)=6$.

Now $G-p=H^-\oplus_vH$.  The rank spreads at $v$ are both one, so the one-vertex-sum formula gives
\[
\mr(G-p)=\mr(K^-)+\mr(K)+2=5+6+2=13.
\]
Since $G-p$ has $16$ vertices, $M(G-p)=3$.
\end{proof}

For $t\ge0$, set $G_0=G$, and for $t\ge1$ obtain $G_t$ by adjoining new vertices $q_1,\ldots,q_t$ and the path
\[
pq_1q_2\cdots q_t.
\]

\begin{theorem}\label{thm:connected-family}
For every $t\ge0$, the connected graph $G_t$ satisfies
\[
\ft(G_t)=M(G_t)=3
<Z^*(G_t)=\frac{10}{3}
<Z(G_t)=4.
\]
Consequently there are infinitely many connected counterexamples to $M\ge Z^*$.
\end{theorem}

\begin{proof}
By Theorem~\ref{E:thm:pendant-new}, $\ft(G_t)=3$, $Z^*(G_t)=10/3$, and $Z(G_t)=4$.  For $t=1$, Corollary~\ref{lem:leaf} and Lemma~\ref{lem:Gminus-p} give $M(G_1)=3$.  For $t\ge2$, the terminal vertex $q_{t-1}$ is a leaf of $G_{t-1}$ and $G_{t-1}-q_{t-1}=G_{t-2}$, so Corollary~\ref{lem:leaf} and induction give $M(G_t)=3$.

\end{proof}

\section{Graphs satisfying \texorpdfstring{$\ft(G)<Z^*(G)=Z(G)$}{ft(G) < Z*(G) = Z(G)}}\label{sec:equality}

\subsection{A family of connected counterexamples}\label{E:sec:Grs}

\begin{figure}[ht]
\centering
\begin{tikzpicture}[scale=1.02,every node/.style={circle,draw,inner sep=1.6pt,font=\small}]
\node (a) at (0,2) {$a$};
\node (b) at (7,2) {$b$};
\node (c) at (3.5,-0.6) {$c$};
\node (al) at (-1.2,2) {$\alpha$};
\node (be) at (8.2,2) {$\beta$};
\node (x1) at (0.8,0.65) {$x_1$};
\node (x2) at (1.65,-0.05) {$x_2$};
\node (x3) at (2.55,-0.45) {$x_3$};
\node (y1) at (6.2,0.65) {$y_1$};
\node (y2) at (5.35,-0.05) {$y_2$};
\node (y3) at (4.45,-0.45) {$y_3$};
\draw (al)--(a)--(b)--(be);
\draw (a)--(c)--(b);
\draw (a)--(x1)--(x2)--(x3)--(c);
\draw (b)--(y1)--(y2)--(y3)--(c);
\end{tikzpicture}
\caption{The order-$11$ graph $G_{2,2}$.}
\label{E:fig:G22}
\end{figure}
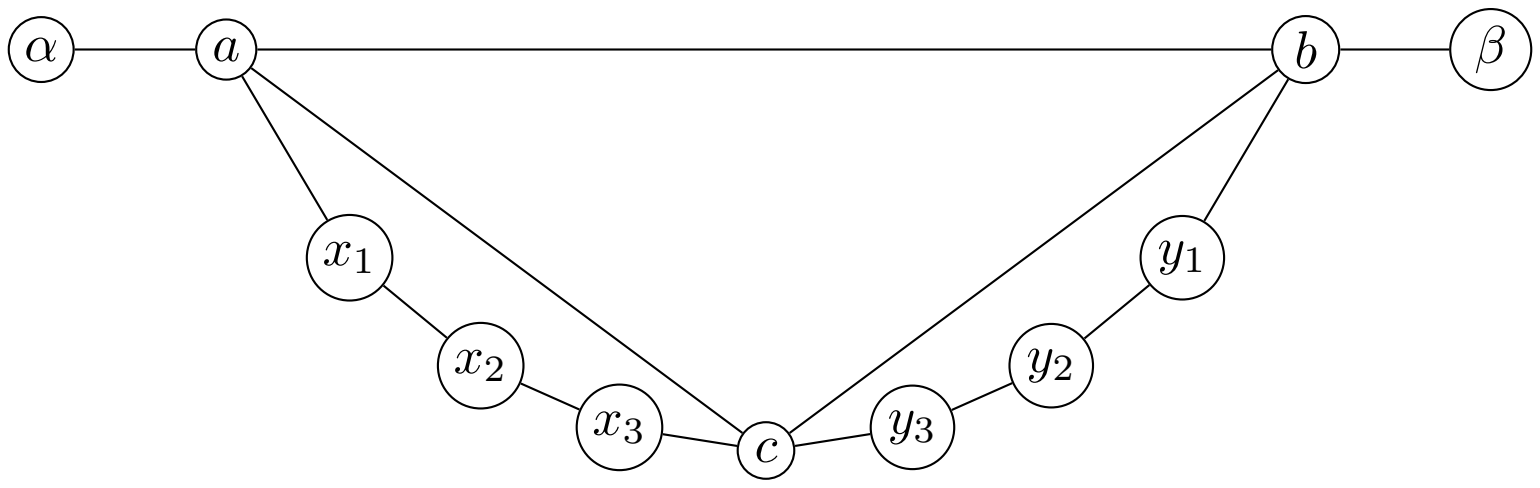

Fix integers $r,s\ge2$.  Define $G_{r,s}$ as follows.  Begin with a triangle
on vertices $a,b,c$.  Add internally disjoint paths
\[
   a-x_1-x_2-\cdots-x_{2r-1}-c
\]
and
\[
   b-y_1-y_2-\cdots-y_{2s-1}-c,
\]
retain the triangle edges $ab,bc,ca$, and attach leaves $\alpha$ and $\beta$
by the edges $a\alpha$ and $b\beta$, respectively.  Thus $ac$ together with
the $x$-path is an odd cycle of order $2r+1$, and $bc$ together with the
$y$-path is an odd cycle of order $2s+1$.  The order of $G_{r,s}$ is
\begin{equation}\label{E:eq:Grs-order}
   |V(G_{r,s})|=2r+2s+3.
\end{equation}
The graph $G_{2,2}$ is shown in Figure~\ref{E:fig:G22}.

\subsubsection{Zero forcing and a fractional fort packing}

\begin{proposition}\label{E:prop:Grs-Z}
For every pair of integers $r,s\ge2$,
$\Z(G_{r,s})=2.$
\end{proposition}

\begin{proof}
The pair $\{\alpha,x_1\}$ is zero forcing.  A forcing sequence
is
\[
   \alpha\to a,
\]
followed by
\[
   x_1\to x_2\to\cdots\to x_{2r-1}\to c,
\]
then $a\to b$, followed by
\[
   c\to y_{2s-1}\to y_{2s-2}\to\cdots\to y_1,
\]
and finally $b\to\beta$.  Thus $\Z(G_{r,s})\le2$.

No singleton is zero forcing.  A nonleaf has degree at least two and cannot
perform a first force when it is the unique initially filled vertex.  If
$\alpha$ is the unique initially filled vertex, then $\alpha\to a$, after
which $a$ has the three white neighbors $b,c,x_1$ and the process stops.  The
case of $\beta$ is symmetric.  Hence $\Z(G_{r,s})\ge2$.
\end{proof}

By symmetry, $\{\beta,y_1\}$ is also a minimum zero forcing set.

For the $x$-thread, define
\begin{align*}
A_x&=\{x_2\}\cup\{x_3,x_5,\ldots,x_{2r-1}\},\\
E_x&=\{x_2,x_4,\ldots,x_{2r-2}\},\\
D_x&=\{x_3\}\cup\{x_4,x_6,\ldots,x_{2r-2}\},
\end{align*}
with an indicated range interpreted as empty if appropriate.  Define
$A_y,E_y,D_y$ analogously.  Set
\begin{align}
F_a&=\{a,\alpha,\beta\}\cup A_x,\label{E:eq:Fa-new}\\
F_b&=\{b,\alpha,\beta\}\cup A_y,\label{E:eq:Fb-new}\\
F_0&=\{c,x_1,y_1\}\cup E_x\cup E_y,\label{E:eq:F0-new}\\
F_1&=\{c,x_1,y_1\}\cup D_x\cup D_y.\label{E:eq:F1-new}
\end{align}

\begin{lemma}\label{E:lem:Grs-forts}
The sets $F_a,F_b,F_0,F_1$ are forts of $G_{r,s}$.
\end{lemma}

\begin{proof}
For $F_a$, the outside vertex $x_1$ has the two neighbors $a,x_2$ in the
fort.  Every outside even vertex $x_{2j}$ with $j\ge2$ has both adjacent odd
$x$-vertices in $F_a$.  The vertex $c$ has $a,x_{2r-1}$ in $F_a$, and $b$
has $a,\beta$ in $F_a$.  Every outside vertex on the $y$-thread has zero
neighbors in $F_a$.  Hence $F_a$ is a fort; the proof for $F_b$ is symmetric.

For $F_0$, the outside vertex $a$ sees $c,x_1$ in the fort and $b$ sees
$c,y_1$.  Every outside odd $x$-vertex other than $x_1$ has two adjacent
vertices in $F_0$; at $x_{2r-1}$ these are $x_{2r-2}$ and $c$.  The same
holds on the $y$-thread, while the leaves have no neighbors in $F_0$.
Thus $F_0$ is a fort.

For $F_1$, the vertices $a$ and $b$ again see respectively $c,x_1$ and
$c,y_1$.  The outside vertex $x_2$ sees $x_1,x_3$, and each later outside
odd $x$-vertex has two adjacent vertices in $F_1$; the terminal one sees
$x_{2r-2},c$.  The $y$-thread is symmetric and the leaves see no fort
neighbors.  Hence $F_1$ is a fort.
\end{proof}

\begin{proposition}\label{E:prop:Grs-Zstar}
For every pair of integers $r,s\ge2$,
$   \Zs(G_{r,s})=2.
$
\end{proposition}

\begin{proof}
Assign weight $1/2$ to each of $F_a,F_b,F_0,F_1$.  The leaves
$\alpha,\beta$ occur exactly in $F_a,F_b$, while $c,x_1,y_1$ occur exactly
in $F_0,F_1$.  The vertex $x_2$ occurs in $F_a,F_0$, and $x_3$ occurs in
$F_a,F_1$.  Each even $x_{2j}$ with $j\ge2$ occurs in $F_0,F_1$, while each
later odd $x$-vertex occurs only in $F_a$.  The same statements hold on the
$y$-thread; finally, $a$ occurs only in $F_a$ and $b$ only in $F_b$.
Therefore every vertex has load at most one, and the four half-weighted forts
form a feasible solution of \eqref{eq:dual} of value $2$.  Thus
$\Zs(G_{r,s})\ge2$.  Proposition~\ref{E:prop:Grs-Z} and
\eqref{eq:hierarchy} give the reverse inequality.
\end{proof}

\subsubsection{The fort number}

The next propagation observation will be used twice.

\begin{lemma}\label{E:lem:thread-new}
Let
\[
   z_0-z_1-\cdots-z_{2m}
\]
be a path whose internal vertices have degree two in the ambient graph, and
let $P,Q$ be disjoint forts.
\begin{enumerate}[label=(\roman*)]
\item If $z_0\in Q$ and $z_1\in P$, then
\[
   z_{2j}\in Q,\qquad z_{2j+1}\in P
\]
for every admissible $j$.
\item If $z_0\notin P\cup Q$ and $z_1\in P$, then no vertex of the path
belongs to $Q$.
\end{enumerate}
\end{lemma}

\begin{proof}
For (i), $z_1\notin Q$.  Since $z_1$ has degree two and already has the
$Q$-neighbor $z_0$, the fort condition for $Q$ forces $z_2\in Q$.
Then $z_2\notin P$, and the fort condition for $P$ forces $z_3\in P$.
Continuing gives the stated alternation.

For (ii), $z_0,z_1\notin Q$.  If $z_2\in Q$, then $z_1$ would have exactly
one neighbor in $Q$.  Hence $z_2\notin Q$, and the same argument propagates
along the path.
\end{proof}

\begin{theorem}\label{E:thm:Grs-ft}
For every pair of integers $r,s\ge2$,
$\ft(G_{r,s})=1.$
\end{theorem}

\begin{proof}
Suppose that $P$ and $Q$ are disjoint forts.  Every fort intersects every
zero forcing set, so $P$ and $Q$ both meet
$
   \{\alpha,x_1\},\, \{\beta,y_1\}.
$
Since the forts are disjoint, each of these pairs is split between them.
After relabeling, assume
$ x_1\in P,
   \,
   \alpha\in Q.
$
There are two cases.

\smallskip
\noindent\emph{Case 1: $y_1\in P$ and $\beta\in Q$.}
Since $\alpha,\beta\notin P$ are leaves, $a,b\notin P$.  At the outside
vertex $a$, the fort $P$ already contains $x_1$ but contains neither
$\alpha$ nor $b$.  Hence $c\in P$, and therefore $c\notin Q$.

If $a\in Q$, Lemma~\ref{E:lem:thread-new}(i), applied to
\[
   a-x_1-x_2-\cdots-x_{2r-1}-c,
\]
gives $c\in Q$, a contradiction.  Thus $a\notin P\cup Q$.  At $a$, the
fort $Q$ contains $\alpha$ while $x_1,c\notin Q$, so the fort condition
forces $b\in Q$.  Lemma~\ref{E:lem:thread-new}(i), now applied to the
$b$--$c$ thread, again gives $c\in Q$, a contradiction.

\smallskip
\noindent\emph{Case 2: $\beta\in P$ and $y_1\in Q$.}
Since $\alpha\notin P$ and $\beta\notin Q$, the leaf condition gives
$a\notin P$ and $b\notin Q$.  If $a\in Q$, then
Lemma~\ref{E:lem:thread-new}(i) on the $x$-thread gives $c\in Q$.
At $a$, the fort $P$ contains $x_1$ but not $\alpha$ or $c$, so the fort
condition forces $b\in P$.  Applying Lemma~\ref{E:lem:thread-new}(i), with the
roles of $P,Q$ reversed, to the $y$-thread yields $c\in P$, contradicting
$c\in Q$.

Hence $a\notin Q$, and therefore $a\notin P\cup Q$.
Lemma~\ref{E:lem:thread-new}(ii) on the $x$-thread gives $c\notin Q$.  But now
at the outside vertex $a$, the fort $Q$ contains $\alpha$, while
$x_1,b,c\notin Q$.  Thus $a$ has exactly one neighbor in $Q$, a final
contradiction.

Both cases are impossible.  Hence no two disjoint forts exist.  Since
$V(G_{r,s})$ is itself a fort, $\ft(G_{r,s})=1$.
\end{proof}

The values of $\ft,Z^*,Z$ in Theorem~\ref{E:thm:intro-main} follow from the preceding results. Also $M(G_{r,s})=2$: these are connected nonpath graphs, so $M\ge2$ by \cite{JohnsonLoewySmith2009}, and $M\le Z=2$.

\begin{corollary}\label{E:cor:order11}
The graph $G_{2,2}$ has order $11$ and satisfies
\[
   \ft(G_{2,2})=1<2=\Zs(G_{2,2})=\Z(G_{2,2}).
\]
\end{corollary}

\subsection{A broader family on two parallel paths}\label{E:sec:Xfamily}

The preceding construction is contained in a much larger family.  Let $n\ge6$
be even and let
$P=x_0x_1\cdots x_n$
be a path.  Add four vertices $p,u,v,q$ and the path
$p-u-v-q.
$
Let
$I=\{0\}\cup I',
   \,
   J=J'\cup\{n\},
$
where $I'$ and $J'$ are nonempty subsets of the odd indices
$\{1,3,\ldots,n-1\}$.  Put
\[
   r=\max I',
   \qquad
   s=\min J',
\]
and assume
\begin{equation}\label{E:eq:Xcond-new}
   3\le r\le s\le n-3.
\end{equation}
Add the edges
\[
   ux_i\quad(i\in I),
   \qquad
   vx_j\quad(j\in J),
\]
and denote the resulting graph by $X(n;I,J)$.  The inequality $r\le s$
gives the usual noncrossing two-parallel-path drawing.

\begin{theorem}\label{E:thm:Xfamily-new}
Every graph $X=X(n;I,J)$ satisfying \eqref{E:eq:Xcond-new} has
\[
   \ft(X)=1<2=\Zs(X)=\Z(X).
\]
\end{theorem}

\begin{proof}
We first show $\Z(X)=2$.  Start with $\{x_0,p\}$ filled.  Apply $p\to u$ and
force successively along $P$ through $x_r$.  At that stage every neighbor of
$u$ except $v$ is filled, so $u\to v$.  Forcing then continues along $P$ to
$x_n$, and finally $v\to q$.  Hence $\Z(X)\le2$.  The graph is not a path,
so $\Z(X)=2$.  Reversing the construction shows that $\{x_n,q\}$ is also a
minimum zero forcing set.

Define
\begin{align}
F_E&=\{x_i:i\text{ is even}\}\cup\{x_i:r\le i\le s\},\label{E:eq:FE-new}\\
F_O&=\{x_0,x_n\}\cup\{x_i:i\text{ is odd}\},\label{E:eq:FO-new}\\
F_L&=\{u,p,q\}\cup\{x_1,\ldots,x_{r-1}\},\label{E:eq:FL-new}\\
F_R&=\{v,p,q\}\cup\{x_{s+1},\ldots,x_{n-1}\}.\label{E:eq:FR-new}
\end{align}
We verify that these sets are forts.  Every path vertex outside $F_E$ is an
odd vertex outside $[r,s]$ and has its two even path neighbors in $F_E$.
Moreover, $u$ has the two neighbors $x_0,x_r$ in $F_E$, while $v$ has
$x_s,x_n$.  For $F_O$, every outside internal path vertex is even and has
its two odd path neighbors in $F_O$; $u$ has $x_0$ and at least one internal
$I'$-neighbor in $F_O$, and similarly for $v$.  For $F_L$, the boundary
vertices $x_0,x_r,v$ see respectively the pairs
\[
   \{x_1,u\},\qquad \{x_{r-1},u\},\qquad \{u,q\}
\]
in the fort, while every vertex farther to the right has either zero or at
least two neighbors in $F_L$.  The verification for $F_R$ is symmetric.

Each vertex lies in at most two of the four forts
\eqref{E:eq:FE-new}--\eqref{E:eq:FR-new}.  Assigning weight $1/2$ to each
therefore gives a feasible fractional fort packing of total value $2$.
Thus $\Zs(X)\ge2$, and $\Zs(X)=2$ follows from $\Z(X)=2$.

It remains to prove $\ft(X)=1$.  Suppose that $A,B$ are disjoint forts.
Both forts must meet the minimum zero forcing pairs $\{x_0,p\}$ and
$\{x_n,q\}$; since the forts are disjoint, each pair is split between them.
After exchanging $A,B$ if necessary, assume
\[
   x_0\in A,
   \qquad
   p\in B.
\]

\smallskip
\noindent\emph{Case 1: $x_n\in A$ and $q\in B$.}
Since $p,q\notin A$ are leaves, $u,v\notin A$.  At $x_0\notin B$ the fort
condition gives
\[
   x_1\in B\quad \mbox{if and only if} \quad u\in B.
\]
If $u\in B$, then $x_1\in B$.  The fort conditions now force
\[
   x_i\in A\quad(i\text{ even}),
   \qquad
   x_i\in B\quad(i\text{ odd}).
\tag{\(*\)}\label{E:eq:alternation-X}
\]
Indeed, when an odd path vertex lies in $B$, it is outside $A$ and all of
its possible spoke neighbors $u,v$ lie outside $A$, so the next even vertex
must lie in $A$; an even internal vertex has no spoke and then forces the
next odd vertex into $B$.  But under \eqref{E:eq:alternation-X}, $u\notin A$
has exactly one neighbor in $A$, namely $x_0$, a contradiction.

Suppose instead that $u\notin B$.  Then $x_1\notin B$.  We claim that
$v\in B$.  Otherwise, $u\notin B$ already has the $B$-neighbor $p$, so the
fort condition forces some $I$-neighbor on $P$ to lie in $B$.  Let $x_k$ be
the first path vertex in $B$.  Then $x_{k-1}\notin B$, its preceding path
neighbor is not in $B$, and any spoke incident with $x_{k-1}$ ends at
$u$ or $v$, neither of which lies in $B$.  Thus $x_{k-1}$ has exactly one
$B$-neighbor, namely $x_k$, a contradiction.  Hence $v\in B$.  Since
$x_n\notin B$, the fort condition gives $x_{n-1}\in B$.  Propagating
backwards gives the same alternating pattern \eqref{E:eq:alternation-X}, in
particular $x_1\in B$, again a contradiction.

\smallskip
\noindent\emph{Case 2: $q\in A$ and $x_n\in B$.}
The leaf conditions give $u\notin A$ and $v\notin B$.  If $u\in B$ and
$v\notin A$, forward alternation from $x_0\in A$ yields $x_n\in A$, a
contradiction.  The symmetric case $u\notin B$ and $v\in A$ is impossible
by backward alternation.  If $u\notin B$ and $v\notin A$, then $u,v$ lie in
neither fort.  Since $x_n\in B$, choosing the first path vertex in $B$ again
produces a predecessor with exactly one $B$-neighbor.

The only remaining possibility is $u\in B$ and $v\in A$.  Forward
alternation through the last $u$-spoke gives $x_r\in B$, while backward
alternation through the first $v$-spoke gives $x_s\in A$.  If $r=s$ this is
an immediate contradiction.  If $r<s$, there are no spokes at
$x_{r+1},\ldots,x_{s-1}$, so alternation across this interval yields
$x_s\in B$ because $r$ and $s$ are both odd.  This again contradicts
$x_s\in A$.

Thus no two disjoint forts exist, and $\ft(X)=1$.
\end{proof}

\begin{remark}\label{E:rem:Grs-special-new}
The family $G_{r,s}$ is contained in Theorem~\ref{E:thm:Xfamily-new}.  Along
the long rail obtained by traversing the two subdivided sides through $c$,
one has
\[
   n=2r+2s-2,
   \qquad
   I=\{0,2r-1\},
   \qquad
   J=\{2r-1,n\}.
\]
\end{remark}

The broader family contains exponentially many labeled examples.

\begin{corollary}\label{E:cor:Xcount-new}
Let $n=2m$ with $m\ge3$.  The construction in
Theorem~\ref{E:thm:Xfamily-new} yields
\[
   N_m=(m-3)2^m+4
\]
distinct labeled choices of $(I,J)$.  In particular,
\[
   N_3=4,
   \qquad
   N_4=20,
   \qquad
   N_5=68,
   \qquad
   N_6=196.
\]
\end{corollary}

\begin{proof}
Write
$
   r=2a-1,
   \,
   s=2b-1,
   \,
   2\le a\le b\le m-1.
$
For fixed $r,s$, there are $2^{a-1}$ choices for $I'$ having maximum $r$ and
$2^{m-b}$ choices for $J'$ having minimum $s$.  Therefore
\begin{align*}
N_m
&=\sum_{a=2}^{m-1}\sum_{b=a}^{m-1}2^{a-1+m-b}\\
&=\sum_{a=2}^{m-1}\bigl(2^m-2^a\bigr)
 =(m-3)2^m+4.
\end{align*}
\end{proof}

\begin{corollary}\label{E:cor:every-order-new}
For every integer $N\ge11$, there exists a connected graph $G$ of order $N$
such that
\[
   \ft(G)=1<2=\Zs(G)=\Z(G)=M(G).
\]
\end{corollary}

\begin{proof}
Start with $G_{2,2}$ and repeatedly subdivide either pendant edge.  Each
subdivision increases the order by one and preserves the three parameters by
Theorem~\ref{E:thm:pendant-new}. The resulting graph is connected and is not a path, so $2\le M(G)\le Z(G)=2$ by \cite{JohnsonLoewySmith2009}.
\end{proof}

\subsection{A necessary condition for equality}

\begin{proposition}\label{E:prop:gate-new}
Suppose
$\Zs(G)=\Z(G)=k$,
let $B$ be a minimum zero forcing set, and suppose that $u\in B$ can perform
a force $u\to w$ at the first step.  Then
$d_G(u)\le2$.
Consequently, every connected graph satisfying $\Zs(G)=\Z(G)$ has
$\delta(G)\le2$.
\end{proposition}

\begin{proof}
Let $(y_F)$ be an optimal fractional fort packing of total weight $k$ and put
\[
   \lambda(z)=\sum_{F\ni z}y_F\le1.
\]
Every fort meets $B$, so
\[
\begin{aligned}
k
&=\sum_Fy_F
 \le\sum_F|F\cap B|y_F
 =\sum_{b\in B}\lambda(b)
 \le|B|=k.
\end{aligned}
\]
Equality holds throughout.  Hence
\[
   \lambda(b)=1\qquad(b\in B),
\]
and every positive-weight fort meets $B$ in exactly one vertex.

Since $u\to w$ is available initially, every neighbor of $u$ other than $w$
belongs to $B$.  Fix $b\in N_G(u)\cap B$.  Any positive-weight fort
containing $b$ contains no other vertex of $B$, in particular it does not
contain $u$ or any other neighbor of $u$ lying in $B$.  The outside vertex
$u$ already has the fort neighbor $b$, so the fort condition forces the only
remaining possible fort neighbor $w$ to belong to that fort.  The total mass
of forts containing $b$ is $\lambda(b)=1$, and the corresponding classes are
disjoint for distinct $b\in N_G(u)\cap B$.  Therefore
\[
   \lambda(w)\ge |N_G(u)\cap B|=d_G(u)-1.
\]
Since $\lambda(w)\le1$, we obtain $d_G(u)\le2$.

For the final statement, the one-vertex graph is immediate.  Otherwise a
minimum zero forcing process has a first force, and the preceding argument
provides a vertex of degree at most two.
\end{proof}

\section{Simultaneous strict inequalities and unbounded differences}\label{sec:separations}

\begin{corollary}\label{cor:disconnected-family}
For every $k\ge1$ there is a graph $G^{(k)}$ satisfying
\[
M(G^{(k)})=\ft(G^{(k)})=3k,
\qquad
Z^*(G^{(k)})=\frac{10k}{3},
\qquad
Z(G^{(k)})=4k.
\]
In particular,
\[
Z^*(G^{(k)})-M(G^{(k)})=\frac{k}{3},
\]
so the gap $Z^*-M$ is unbounded.
\end{corollary}

\begin{proof}
Take the disjoint union of $k$ copies of the graph $D$ in Theorem~\ref{thm:main} and apply Lemma~\ref{lem:additivity}.
\end{proof}

\begin{theorem}\label{thm:simultaneous}
Let $E=G_{2,2}$ be the order-eleven graph of Section~\ref{sec:equality}, and let $D$ be the order-seventeen graph of Section~\ref{sec:counter17}. For integers $a,b\ge0$ with $a+b>0$, put $L_{a,b}=aE\mathbin{\dot\cup}bD$. Then
\[
|V(L_{a,b})|=11a+17b,
\]
and
\[
\bigl(\ft(L_{a,b}),M(L_{a,b}),Z^*(L_{a,b}),Z(L_{a,b})\bigr)
=\left(a+3b,\ 2a+3b,\ 2a+\frac{10b}{3},\ 2a+4b\right).
\]
If $a,b\ge1$, all three inequalities in $\ft<M<Z^*<Z$ are strict. If $b=0$, then $Z^*=Z=M=2a$ while $\ft=a$, so $Z-\ft$ is unbounded under $Z^*=Z$.
\end{theorem}
\begin{proof}
Apply Lemma~\ref{lem:additivity} to the exact parameter values of $E$ and $D$. The consecutive differences are $a,b/3,2b/3$.
\end{proof}

For example, $L_{1,1}$ has order twenty-eight and parameters
\[
\ft=4<M=5<Z^*=\frac{16}{3}<Z=6.
\]
These simultaneous and unbounded separations use disconnected graphs. The connected infinite families established earlier have fixed parameter values and are not assertions of connected unbounded gaps.

\section{Concluding remarks}
The constructions in Sections~\ref{sec:counter17} and \ref{sec:equality} answer the two questions in the negative. Although the differences in Section~\ref{sec:separations} are unbounded, the graphs used there are disconnected. This leads to the following questions.
\begin{question}
Is $Z^*(G)-M(G)$ unbounded among connected graphs?
\end{question}
\begin{question}
Is $Z(G)-\ft(G)$ unbounded among connected graphs satisfying $Z^*(G)=Z(G)$?
\end{question}
The examples in Section~\ref{sec:equality} satisfy $\ft(G)=Z(G)/2$.
\begin{question}
If $Z^*(G)=Z(G)$, must $\ft(G)\ge Z(G)/2$?
\end{question}
We do not claim that the counterexamples of orders $11$ and $17$ have minimum order.

\section*{Acknowledgments}

The author acknowledges the use of ChatGPT (OpenAI)
as an auxiliary research tool in exploring mathematical
ideas, developing and refining proofs, performing
computational checks, and improving the presentation
of the manuscript. The author takes full responsibility
for the correctness, originality, and content of this work.

\bibliographystyle{plain}
\bibliography{references}
\end{document}